\documentclass[11pt,a4paper]{article}
\usepackage[margin=27mm]{geometry}
\usepackage{amsmath,amssymb,enumerate,latexsym,graphicx,bm,tikz,url}
\usetikzlibrary{decorations.pathreplacing}
\newtheorem{theorem}{Theorem}
\newtheorem{lemma}[theorem]{Lemma}
\newtheorem{proposition}[theorem]{Proposition}

\newcommand{\LSposition}[4]{%
  \begin{scope}[shift={(#1,#2)}]

    \foreach \a/\b/\r in {#3}{
      \draw[step=10pt]
        (\a,\r) grid (\b,{\r+1});
    }

    \foreach \x/\y in {#4}{
      \draw (\x,\y) -- ++(1,1);
    }

  \end{scope}
}
\newcommand{\LSbrace}[3]{%
  \draw[decorate,
    decoration={brace,mirror,amplitude=3pt}]
    (#1,-0.15) -- (#2,-0.15)
    node[midway,below=5pt] {#3};
}
\tikzset{
  LSwhite/.style={
    circle,draw,fill=white,
    inner sep=0pt,minimum size=5pt
  },
  LSblack/.style={
    circle,draw,fill=black,
    inner sep=0pt,minimum size=5pt
  }
}

\title{A New Combinatorial Game, LinkStones: Definition and Properties}
\author{Hiromi Oginuma\thanks{Graduate School of Humanities and Sciences, Nara Women's University, xah\_oginuma@cc.nara-wu.ac.jp} \and Masato Shinoda\thanks{Division of Natural Sciences, Nara Women's University, shinoda@cc.nara-wu.ac.jp}}
\date{}
\begin{document}
\maketitle
\begin{abstract}
We introduce a new impartial combinatorial game, LinkStones, in which players place one or more stones adjacent to previously placed stones. We obtain weak solutions for rectangular boards with at most three rows and establish periodic patterns of winning positions on certain circular and toroidal boards. The selective sum of games plays an important role in our analysis. We further generalize LinkStones to finite connected graphs and determine the winner on $d$-dimensional hypercube graphs for $1\leq d\leq5$. For trees, we prove that the second player has a winning strategy if and only if the underlying graph has a perfect matching. We also discuss open problems and possible directions for further research.
\end{abstract}

\section{Introduction}

Combinatorial game theory deals with various finite, deterministic, two-player zero-sum games of perfect information (see, for example, \cite{alb19,con01,sie13}). An important goal of mathematical analysis is to solve these games, either weakly or strongly. A weak solution determines the outcome of a game and provides a winning strategy from the initial position, whereas a strong solution does so for every legal position. From the perspective of game design, it is also desirable to devise rules that make the games enjoyable to play. In this paper, we introduce a new game called LinkStones, explain its rules, and present our research objectives and partial results. In the latter part of the paper, we discuss directions for mathematical generalization.

This paper is a revised English version of Oginuma and Shinoda (2025) \cite{ogs25}, originally published in Japanese in the Proceedings of the 30th Game Programming Workshop of the Information Processing Society of Japan (IPSJ).
The present version includes minor corrections and revisions. For the policy of the IPSJ regarding the reuse
of published research reports by their authors, see \url{https://www.ipsj.or.jp/english/copyright/guidelines.html} (Article 5). As in the original Japanese paper, some proofs are presented in abbreviated form or their details are omitted. We intend to provide complete proofs in a future expanded version of this paper.

\smallskip

\section{Rules of LinkStones}

We explain the rules of LinkStones using a standard Othello (Reversi) set, which consists of an $8\times 8$ board and double-sided discs, black on one side and white on the other. We refer to these discs as stones throughout this paper. The two players take turns, starting with the first player on an empty board. Legal moves are defined as follows.

\begin{itemize}
\item[1] On the first move, the first player places a stone on any one square of the board.
\item[2] On each subsequent move, the player to move may place stones on empty squares that are orthogonally adjacent (horizontally or vertically, but not diagonally) to squares already occupied by stones. Several stones may be placed simultaneously, but at least one stone must be placed.
\item[3] The game ends when all squares are occupied. The player who places the last stone or stones wins.
\end{itemize}

A distinctive feature of this game is that a player can simultaneously occupy several squares adjacent to previously occupied squares. In actual play, illegal moves can be prevented by keeping all existing stones black and placing new stones white side up. After verifying that every white stone is adjacent to a black stone, the players turn the white stones over to black and pass the turn. For example, from the position on the left below, the player to move places white stones as shown on the right, and turns them over after both players have confirmed that the move is legal.

\begin{center}
\begin{tikzpicture}[x=12pt,y=12pt]

  \draw[step=12pt] (0,0) grid (8,8);

  \foreach \x/\y in {4/5,3/4,4/4,5/4}{
    \fill (\x+0.5,\y+0.5) circle[radius=4pt];
  }

  \begin{scope}[xshift=110pt]

    \draw[step=12pt] (0,0) grid (8,8);

    \foreach \x/\y in {4/5,3/4,4/4,5/4}{
      \fill (\x+0.5,\y+0.5) circle[radius=4pt];
    }

    \foreach \x/\y in {4/3,5/3,3/5,4/6}{
      \filldraw[fill=white,draw=black]
        (\x+0.5,\y+0.5) circle[radius=4pt];
    }

  \end{scope}

\end{tikzpicture}
\end{center}

One characteristic of this game is the large number of legal moves available during play. In the left diagram, eight squares are adjacent to existing stones, so there are $2^8-1=255$ legal moves. In the right diagram, there are $2^{11}-1=2047$ legal moves.

\smallskip

\section{Research objectives and basic results}

Since this is a finite, deterministic, two-player zero-sum game of perfect information with no draws, either the first or the second player has a winning strategy. The outcome on an $8\times8$ board has not yet been determined. As a first step, we consider rectangular boards of size $k\times N$ for small $k$, obtaining the following results. We obtain weak solutions for rectangular boards with at most three rows, as summarized in the following theorem.

\medskip

\begin{theorem}[Oginuma \cite{ogi25}]
The outcome of LinkStones on a $k\times N$ board for $k=1,2,3$ is as follows.\\
(i) On a $1\times N$ board, the first player wins if $N$ is odd, and the second player wins if $N$ is even.\\
(ii) On a $2\times N$ board, the first player wins if $N\equiv 0 \mbox{ or } 2\pmod3$, and the second player wins if $N\equiv 1\pmod 3$.\\
(iii) On a $3\times N$ board, the first player wins for every $N$.
\end{theorem}

\medskip

The above theorem suggests that the first player is more likely to have a winning strategy as the width of the board increases. This advantage may arise from the freedom to place the first stone anywhere on the board. In contrast, consider a circular \(k\times N\) board (\(k=1,2\)), obtained by connecting the leftmost and rightmost squares in each row. On such a board, all opening moves are equivalent. We obtain the following results.

\medskip

\begin{theorem}
The outcome of LinkStones on a circular $k\times N$ board for $k=1,2$ is as follows.\\
(i) On a circular $1\times N$ board, the first player wins if $N\equiv1\pmod3$, and the second player wins if $N\equiv0$ or $2\pmod3$.\\
(ii) On a circular $2\times N$ board, the first player wins if $N\equiv 2, 5,\mbox{or } 8\pmod {10}$, and the second player wins otherwise.
\end{theorem}

\medskip

Thus, removing the first player's freedom of choice on the opening move appears to reduce the first player's advantage and give a slight advantage to the second player, who now has the first meaningful choice of move. Further investigation is needed. The result for boards of size $3\times N$ is given later in Theorem 9.

The results presented so far concern weak solutions. Strong solutions have not yet been obtained except
for the case $k=1$. Determining the Sprague--Grundy numbers (see \cite{alb19,con01,sie13} for background) of individual positions is also difficult in general. Here we present a result for the initial position on a $1\times N$ board.

\medskip

\begin{theorem}[\cite{ogi25}]
The Sprague--Grundy number of the initial position of LinkStones on a $1\times N$ board is $0$ if $N$ is even and $1$ if $N$ is odd.
\end{theorem}

\medskip

Theorems 1, 2, and 3 are proved in Section 4.

\smallskip

\section{Analysis of rectangular and periodic boards}
To analyze LinkStones on rectangular and periodic boards, we first recall the notion of the selective sum of games, which plays an important role in our analysis. In the usual disjunctive sum $G_1+G_2+\cdots+G_n$,
a player makes a move in exactly one component on each turn.
In contrast, in the selective sum, denoted by $G_1\vee G_2\vee\cdots\vee G_n$, a player selects any nonempty subset of the components and makes a legal move in each selected component simultaneously. As we shall see, LinkStones provides a natural example of a game in which selective sums arise.
The following well-known result on selective sums (see \cite[p. 175]{con01}) is fundamental to our analysis.

\smallskip

\begin{theorem}
The selective sum $G_1\vee G_2\vee\cdots\vee G_n$ is a $\mathcal P$-position, that is, a second-player win, if and only if every component $G_1,G_2,\ldots,G_n$ is a $\mathcal P$-position.
\end{theorem}

\smallskip

{\bf Proof.}
We prove the assertion by induction on the maximum possible number of remaining moves. If at least one component is an ${\cal N}$-position, the player to move can move every ${\cal N}$-component to a ${\cal P}$-position simultaneously, leaving the other components unchanged. On the other hand, if all components are
${\cal P}$-positions, any legal move must turn at least one component into an ${\cal N}$-position. This proves the theorem. \hfill $\Box$

\medskip

Using Theorem 4, we now prove Theorems 1 and 2.

\medskip

\textbf{Proof of Theorem 1(i).} On a $1\times1$ board, the first player places a stone and immediately wins. On a $1\times2$ board, the first player places a stone and the second player occupies the remaining square, thereby winning.

On a $1\times N$ board with odd $N\geq3$, the first player places the initial stone at an end of the board. The second player must occupy the adjacent square, and the remainder of the game is uniquely determined. The first player occupies the last square, at the opposite end, and wins. Note that the position with a stone at one end and an even number of remaining empty squares is a $\mathcal P$-position.

If $N\geq4$ is even and the first player places the initial stone at an end, the remainder of the game is uniquely determined and the second player wins. If the initial stone is not at an end, the empty squares form two rows on either side of the stone, one of odd length and the other of even length.

\begin{center}
\begin{tikzpicture}[x=15pt,y=15pt]

  \draw[step=15pt] (0,0) grid (8,1);
  \fill (3.5,0.5) circle[radius=5pt];

\end{tikzpicture}
\end{center}

The second player places a stone only on the side of odd length (the left side in the diagram). Both sides then contain an even number of empty squares. The resulting position is a selective sum of $\mathcal P$-positions and hence is a $\mathcal P$-position by Theorem 4. \hfill $\Box$

\medskip

Before proving Theorem 1(ii), we define the positions $Q_m$ and $R_m$ as follows.

\begin{center}
\begin{tikzpicture}[x=15pt,y=15pt]

  \draw[step=15pt] (0,0) grid (9,2);

  \draw (0,0) -- (1,1);
  \draw (0,1) -- (1,2);

  \node[left] at (-0.3,1) {$Q_m$:};

  \draw[decorate,decoration={brace,mirror,amplitude=3pt}]
    (1,-0.12) -- (9,-0.12)
    node[midway,below=5pt] {$m$};

  \begin{scope}[yshift=-54pt]

    \draw[step=15pt] (1,0) grid (9,2);
    \draw (0,0) rectangle (1,1);

    \draw (0,0) -- (1,1);
    \draw (1,1) -- (2,2);

    \node[left] at (-0.3,1) {$R_m$:};

    \draw[decorate,decoration={brace,mirror,amplitude=3pt}]
      (1,-0.12) -- (9,-0.12)
      node[midway,below=5pt] {$m$};

  \end{scope}

\end{tikzpicture}
\end{center}

These positions arise during play on a $2\times N$ board. Occupied squares are omitted, and squares marked with a diagonal line indicate squares that can be occupied on the next move. For example, $Q_{N-2}$ arises when the first and second players each place one stone in the leftmost column of a $2\times N$ board.

\medskip

\begin{lemma}
The position $Q_m$ is a $\mathcal P$-position if and only if  $m\equiv 2\pmod3$. The position $R_m$ is a $\mathcal P$-position if and only if  $m\equiv1\pmod3$.

\end{lemma}

\medskip

\textbf{Proof.} First we establish sufficiency. The positions $Q_2$ and $R_1$, can be shown to be $\mathcal P$-positions by examining all possible plays. For $k\geq1$, there are two available squares in $R_{3k+1}$, so the first player has $2^2-1=3$ legal moves. In each case, the second player can move to $Q_{3(k-1)+2}$. Similarly, in $Q_{3k+2}$ the first player has three legal moves, and in each case the second player can move to $R_{3k+1}$.

We now establish necessity. In $Q_{3k}$, the first player can move to $Q_{3(k-1)+2}$ by occupying both marked squares. In $Q_{3k+1}$, the first player can move to $R_{3k+1}$ by occupying just one marked square. In $R_{3k}$, the first player can move to $Q_{3(k-1)+2}$ by occupying one marked square. In $R_{3k+2}$, the first player can move to $R_{3k+1}$ by occupying both marked squares.
\hfill $\Box$

\medskip

\textbf{Proof of Theorem 1(ii).} We describe winning strategies on a $2\times N$ board according to the remainder of $N$ modulo 3. First, suppose $N=3k$. The first player wins by initially placing a stone in the second column from an end.

\begin{center}
\begin{tikzpicture}[x=15pt,y=15pt]

  \draw[step=15pt] (0,0) grid (6,2);

  \foreach \x/\y in {0/0,1/1,2/0}{
    \draw (\x,\y) -- ++(1,1);
  }

  \fill (1.5,0.5) circle[radius=5pt];

  \node at (6.5,1) {$\to$};

  \begin{scope}[xshift=105pt]

    \draw[step=15pt] (0,0) grid (6,2);

    \foreach \x/\y in {0/0,1/1,2/1,3/0}{
      \draw (\x,\y) -- ++(1,1);
    }

    \foreach \x in {1,2}{
      \fill (\x+0.5,0.5) circle[radius=5pt];
    }

  \end{scope}

\end{tikzpicture}
\end{center}

If the second player occupies only the square immediately to the right, as shown above, the resulting position is the selective sum of $R_1$ and $R_{3(k-1)}$, and is therefore an $\mathcal N$-position by Theorem 4 and Lemma 5.

If the second player occupies only the square immediately to the left of the initial stone, the resulting position is the selective sum of an isolated marked square and $R_{3(k-1)+1}$. Since an isolated marked square is an $\mathcal N$-position, this is again an $\mathcal N$-position by Theorem 4 and Lemma 5.

\begin{center}
\begin{tikzpicture}[x=15pt,y=15pt]

  \draw[step=15pt] (0,0) grid (6,2);

  \foreach \x/\y in {0/0,1/1,2/0}{
    \draw (\x,\y) -- ++(1,1);
  }

  \fill (1.5,0.5) circle[radius=5pt];

  \node at (6.5,1) {$\to$};

  \begin{scope}[xshift=105pt]

    \draw[step=15pt] (0,0) grid (6,2);

    \foreach \x/\y in {0/1,1/1,2/0}{
      \draw (\x,\y) -- ++(1,1);
    }

    \foreach \x in {0,1}{
      \fill (\x+0.5,0.5) circle[radius=5pt];
    }

  \end{scope}

\end{tikzpicture}
\end{center}

For each of the other five possible moves of the second player, the first player can also win by choosing an appropriate move. In finding these responses, we repeatedly use the fact that a selective sum containing even one isolated marked square is necessarily an $\mathcal N$-position.

Next, suppose $N=3k+1$. If the first player initially occupies a square in an end column, the second player can win by occupying only the other square in that column, producing $Q_{3(k-1)+2}$. Similarly, if the first player occupies a square in column $3l+1$ from an end, the second player occupies only the other square in the same column, producing the selective sum of $Q_{3(l-1)+2}$ and $Q_{3(k-l-1)+2}$. If the first player occupies a square in column $3l+2$, the second player occupies only the adjacent square in column $3l+3$, producing the selective sum of $R_{3l+1}$ and $R_{3(k-l-1)+1}$. If the first player occupies a square in column $3l+3$, the second player occupies only the adjacent square in column $3l+2$, producing the same selective sum. In each case the second player wins.

Finally, suppose $N=3k+2$. The first player wins by placing the initial stone in an end column, producing $R_{3k+1}$. \hfill $\Box$

\medskip

The proof of Theorem 1(iii) follows from the next two lemmas.

\medskip

\begin{lemma}
The following ten positions are all $\mathcal P$-positions.
\begin{center}
\begin{tikzpicture}[x=10pt,y=10pt,scale=1.35]


  \LSposition{0}{0}
    {0/2/0,1/2/1}
    {0/0,1/1}

  \LSposition{3.5}{0}
    {0/2/0,1/2/1,0/2/2}
    {0/0,1/1,0/2}

  \LSposition{7}{0}
    {0/4/0,1/4/1,0/4/2}
    {0/0,1/1,0/2}

  \LSposition{12.5}{0}
    {0/6/0,1/6/1,2/6/2}
    {0/0,1/1,2/2}

  \LSposition{20}{0}
    {1/7/0,0/7/1,1/7/2}
    {1/0,0/1,1/2}


  \LSposition{0}{-4.5}
    {1/2/0,0/2/1,1/2/2}
    {1/0,0/1,1/2}

  \LSposition{3.5}{-4.5}
    {1/3/0,0/3/1,0/3/2}
    {1/0,0/1,0/2}

  \LSposition{8}{-4.5}
    {1/5/0,0/5/1,1/5/2}
    {1/0,0/1,1/2}

  \LSposition{14.5}{-4.5}
    {0/5/0,1/5/1,3/5/2}
    {0/0,1/1,2/1,3/2}

  \LSposition{21}{-4.5}
    {0/6/0,1/6/1,0/6/2}
    {0/0,1/1,0/2}

\end{tikzpicture}
\end{center}

\end{lemma}

\medskip

\begin{lemma}
For $k\geq3$, each of the following positions is a $\mathcal P$-position.
\begin{center}
\begin{tikzpicture}[x=10pt,y=10pt,scale=1.35]

  \LSposition{0}{0}
    {0/8/0,1/8/1,2/8/2}
    {0/0,1/1,2/2}

  \LSposition{9.5}{0}
    {0/8/0,1/8/1,0/8/2}
    {0/0,1/1,0/2}

  \LSposition{20}{0}
    {0/8/0,-1/8/1,0/8/2}
    {0/0,-1/1,0/2}

  \foreach \x in {0,9.5,20}{
    \draw[decorate,
      decoration={brace,mirror,amplitude=3pt}]
      (\x,-0.15) -- ({\x+8},-0.15)
      node[midway,below=5pt] {$2k$};
  }

\end{tikzpicture}
\end{center}
\end{lemma}

\medskip

Lemma 6 follows by examining all possible plays starting from each legal move of the first player. Lemma 7 follows by induction on $k$: for every legal move of the first player, either an isolated marked square appears or the second player can move to one of the three types of $\mathcal P$-positions shown above. Details are given in \cite{ogi25} and omitted here.

\medskip

\textbf{Proof of Theorem 1(iii) (outline).} We show that the first player wins on a $3\times N$ board for every $N$. For $1\leq N\leq5$, the winning opening moves shown below can be verified directly by examining all possible plays, also using Lemma 6.
\begin{center}
\begin{tikzpicture}[x=10pt,y=10pt,scale=1.35]

  \foreach \s/\n/\a/\b in
    {0/1/0/0,2/2/0/1,5/3/1/1,9/4/0/1,14/5/1/1}{
    \begin{scope}[shift={(\s,0)}]

      \draw[step=10pt] (0,0) grid (\n,3);
      \fill (\a+0.5,\b+0.5) circle[radius=3.3pt];

    \end{scope}
  }

\end{tikzpicture}
\end{center}

If $N\geq6$ is even, the first player can move to a $\mathcal P$-position by placing the initial stone in the middle row of an end column, as for $N=4$, by Lemma 7. If $N\geq7$ is odd, the first player places the initial stone in the middle row of the second column from an end, as for $N=5$. Every move of the second player either creates an isolated marked square or allows the first player to move to a selective sum of known $\mathcal P$-positions from Lemmas 6 and 7. \hfill $\Box$

\medskip 

\textbf{Proof of Theorem 2(i).} On a circular $1\times N$ board, the opening move produces a linear $1\times(N-1)$ board with both end squares marked. Subsequent moves are equivalent to removing one stone from either end or two stones in total, one from each end. The outcome of this removal game is the same as that of a subtraction game allowing removal of one or two stones. Thus the first player in the original game wins if $N-1$ is divisible by 3, and the second player wins otherwise. \hfill $\Box$

\medskip 

\textbf{Proof of Theorem 2(ii).} For $1\leq N\leq 5$, the result can be verified directly by examining all possible plays. We therefore assume $N\geq6$ in the following proof. Immediately after the first player's opening move, the second player's legal moves are as follows (the left and right ends are identified).
\begin{center}
\begin{tikzpicture}[x=10pt,y=10pt,scale=1.35]

  \draw[step=10pt] (0,0) grid (9,2);

  \foreach \x/\y in {1/1,8/1,0/0}{
    \draw (\x,\y) -- ++(1,1);
  }

  \fill (0.5,1.5) circle[radius=3.3pt];

  \LSbrace{0}{9}{$N$}

\end{tikzpicture}
\end{center}
There are seven possible moves corresponding to nonempty subsets of the three marked squares above. By symmetry, it suffices to consider the following resulting positions. Occupied squares are omitted.
\begin{center}
\begin{tikzpicture}[x=10pt,y=10pt,scale=1.35]

  \begin{scope}[shift={(4,4.2)}]
    \LSposition{0}{0}
      {0/9/0,2/8/1}
      {0/0,1/0,8/0,2/1,7/1}
    \LSbrace{0}{9}{$N$}
  \end{scope}

  \begin{scope}[shift={(15,4.2)}]
    \LSposition{0}{0}
      {0/9/0,1/8/1}
      {0/0,8/0,1/1,7/1}
    \LSbrace{0}{9}{$N$}
  \end{scope}

  \begin{scope}[shift={(0,0)}]
    \LSposition{0}{0}
      {0/8/0,0/8/1}
      {0/0,7/0,0/1,7/1}
    \LSbrace{0}{8}{$N-1$}
  \end{scope}

  \begin{scope}[shift={(10,0)}]
    \LSposition{0}{0}
      {0/8/0,1/8/1}
      {0/0,7/0,1/1,7/1}
    \LSbrace{0}{8}{$N-1$}
  \end{scope}

  \begin{scope}[shift={(20,0)}]
    \LSposition{0}{0}
      {0/8/0,1/7/1}
      {0/0,7/0,1/1,6/1}
    \LSbrace{0}{8}{$N-1$}
  \end{scope}

\end{tikzpicture}
\end{center}
In the first case, an isolated marked square appears, so the first player wins. To deal with the remaining cases, we introduce the following four positions.

\begin{center}
\begin{tikzpicture}[x=10pt,y=10pt,scale=1.35]

  \begin{scope}[shift={(0,0)}]
    \node[left] at (-0.3,1) {$A_m$:};
    \LSposition{0}{0}
      {0/8/0,0/8/1}
      {0/0,0/1,7/0,7/1}
    \LSbrace{1}{7}{$m$}
  \end{scope}

  \begin{scope}[shift={(15,0)}]
    \node[left] at (-0.3,1) {$B_m$:};
    \LSposition{0}{0}
      {0/8/0,0/9/1}
      {0/0,0/1,7/0,8/1}
    \LSbrace{1}{7}{$m$}
  \end{scope}

  \begin{scope}[shift={(0,-5)}]
    \node[left] at (-0.3,1) {$C_m$:};
    \LSposition{0}{0}
      {1/10/0,0/9/1}
      {1/0,0/1,9/0,8/1}
    \LSbrace{2}{9}{$m+1$}
  \end{scope}

  \begin{scope}[shift={(15,-5)}]
    \node[left] at (-0.3,1) {$D_m$:};
    \LSposition{0}{0}
      {1/9/0,0/10/1}
      {1/0,0/1,8/0,9/1}
    \LSbrace{2}{8}{$m$}
  \end{scope}

\end{tikzpicture}
\end{center}

\begin{lemma}
The positions $A_m,C_m,D_m$ are $\mathcal P$-positions if and only if $m\equiv3$ or $8$, $m\equiv0,4$ or $7$, and $m\equiv2,5$ or $9$, respectively (all modulo $10$). The position $B_m$ is an $\mathcal N$-position for every $m$.
\end{lemma}

\medskip

\textbf{Proof.} For $m\leq2$, each position can be classified as a $\mathcal P$- or $\mathcal N$-position by examining all possible plays. Of these, $C_0$ and $D_2$ are $\mathcal P$-positions. For $m\geq3$, the options of each position are as follows.\\

$A_m \to A_{m-2},A_{m-1},B_{m-2},B_{m-1},C_{m-2},D_{m-2}$

$B_m\to A_{m-1},A_{m},B_{m-2},B_{m-1},C_{m-2},C_{m-1},D_{m-2},D_{m-1}$

$C_m\to A_{m},B_{m-1},B_{m},C_{m-2},C_{m-1}$

$D_m\to A_{m},B_{m-1},B_{m},D_{m-2},D_{m-1}$\\

The result follows by checking successively whether at least one of these options is a $\mathcal P$-position.\\

\begin{tabular}{|c|c|c|c|c|c|c|c|c|c|c|}
\hline
$m$ & 1 & 2 & 3 & 4 & 5 & 6 & 7 & 8 & 9 & 10 \\\hline
$A_m$ & ${\cal N}$ & ${\cal N}$ & ${\cal P}$ & ${\cal N}$ & ${\cal N}$ & ${\cal N}$ & ${\cal N}$ & ${\cal P}$ & ${\cal N}$ & ${\cal N}$  \\\hline
$B_m$ & ${\cal N}$ & ${\cal N}$ & ${\cal N}$ & ${\cal N}$ & ${\cal N}$ & ${\cal N}$ & ${\cal N}$ & ${\cal N}$ & ${\cal N}$ & ${\cal N}$ \\\hline
$C_m$ & ${\cal N}$ & ${\cal N}$ & ${\cal N}$ & ${\cal P}$ & ${\cal N}$ & ${\cal N}$ & ${\cal P}$ & ${\cal N}$ & ${\cal N}$ & ${\cal P}$ \\\hline
$D_m$ & ${\cal N}$ & ${\cal P}$ & ${\cal N}$ & ${\cal N}$ & ${\cal P}$ & ${\cal N}$ & ${\cal N}$ & ${\cal N}$ & ${\cal P}$ & ${\cal N}$  \\
\hline
\end{tabular}

\medskip\medskip

The table classifies the positions for $1\leq m\leq10$. By checking the cases \(m=11,12\) and using the above recurrence relations, we obtain by induction that the pattern of \(\mathcal N\)- and \(\mathcal P\)-positions repeats with period 10. \hfill $\Box$

\medskip

\textbf{Proof of Theorem 2(ii) (continued).} In response to the opening move, the second player can move to one of $A_{N-3},B_{N-4},D_{N-4},D_{N-5}$. Thus, modulo 10, the second player wins by moving to $A_{N-3}$ when $N\equiv1$ or 6, to $D_{N-4}$ when $N\equiv3,6$ or 9, and to $D_{N-5}$ when $N\equiv0,4$ or 7. When $N\equiv2,5$ or 8, no such move exists and the first player wins. \hfill $\Box$

\medskip

On circular $k\times N$ boards with $k\geq3$, the first player retains a choice of opening move (for example, in the top row or an interior row). To remove this advantage, we also identify the top and bottom rows, obtaining a toroidal board. Here we present the result for $k=3$ and part of its proof. The winner varies with $N$, but the second player has a slight advantage overall. Again, this appears to be because the second player has the first meaningful choice of move.

\medskip

\begin{theorem}
On a toroidal $3\times N$ board (with both pairs of opposite sides identified), LinkStones is a first-player win if  $N\equiv 3,4,7,11,13,17,$\mbox{ or }$20 \pmod{22}$, and a second-player win otherwise.
\end{theorem}

\medskip

\textbf{Proof (outline).} As in the proof of Theorem 2(ii), we introduce several types of positions arising during play (nine types in total, analogous to $A_m,\ldots,D_m$), examine their options successively, and determine the periods of the $\mathcal P$- and $\mathcal N$-positions. Two of these types are shown below.

\begin{center}
\begin{tikzpicture}[x=10pt,y=10pt,scale=1.35]

  \begin{scope}[shift={(0,0)}]

    \node[left] at (-0.3,1.5) {$X_m$:};

    \LSposition{0}{0}
      {0/8/0,0/8/1,0/8/2}
      {0/0,0/1,0/2,7/0,7/1,7/2}

    \LSbrace{1}{7}{$m$}

  \end{scope}

  \begin{scope}[shift={(13,0)}]

    \node[left] at (-0.3,1.5) {$Y_m$:};

    \LSposition{0}{0}
      {0/10/0,1/9/1,0/10/2}
      {0/0,1/1,0/2,9/0,8/1,9/2}

    \LSbrace{2}{8}{$m$}

  \end{scope}

\end{tikzpicture}
\end{center}

Note that the top and bottom of both $X_m$ and $Y_m$ are identified. We find that $X_m$ is a $\mathcal P$-position for $m\equiv7,11,20$, and $Y_m$ for $m\equiv1,10,14,17$ (all modulo 22). Thus, for example, when $N\geq 3$ and $N\equiv1,10,14 \pmod{22}$, the second player can win by placing stones in both other squares of the column containing the initial stone, thereby producing $X_{N-3}$. (The remainder of the proof is omitted.) \hfill $\Box$

\medskip

To conclude this section, we prove Theorem 3. Consider the selective sum of rows of $a$ and $b$ squares arising during play, as shown below.

\begin{center}
\begin{tikzpicture}[x=10pt,y=10pt,scale=1.35]

  \begin{scope}
    \LSposition{0}{0}
      {0/3/0}
      {2/0}
    \LSbrace{0}{3}{$a$}
  \end{scope}

  \begin{scope}[shift={(4,0)}]
    \LSposition{0}{0}
      {0/5/0}
      {0/0}
    \LSbrace{0}{5}{$b$}
  \end{scope}

\end{tikzpicture}
\end{center}
We denote its Sprague--Grundy number by $g(a,b)$ and set $g(0,0)=0$ for the terminal position.

\medskip

\textbf{Proof of Theorem 3.} We determine $g(a,b)$ according to the parity of $a$ and $b$. First, the characterization of $\mathcal P$-positions of selective sums gives $g(2p,2q)=0$. Furthermore,
\begin{itemize}
\item $g(2p,2q+1)=3$ if $p>q$, and $g(2p,2q+1)=1$ if $p\leq q$;
\item $g(2p+1,2q+1)=2$,
\end{itemize}
these formulas follow by induction. Consequently, for even $N$, the initial position is a second-player win and has Sprague--Grundy number 0. For odd $N$, the positions reachable by the opening move have Sprague--Grundy numbers 0 or 2, so the initial position has Sprague--Grundy number 1. \hfill $\Box$

\smallskip

\section{LinkStones on graphs}

Departing from the practical setting of placing stones on a board, we generalize LinkStones to a game on a finite graph. The initial board is represented by a connected finite graph $G=(V,E)$, whose vertices correspond to squares and whose edges represent adjacency. Initially, all vertices are white. After the opening move, black vertices represent unoccupied vertices available for the next move, while white vertices represent those not yet available.
\begin{center}
\begin{tikzpicture}[x=14pt,y=14pt]

  \draw[step=14pt] (0,0) grid (3,2);

  \node at (4,1) {$=$};

  \begin{scope}[shift={(5,0)}]
    \node[LSwhite] (a) at (0,1.75) {};
    \node[LSwhite] (b) at (1.5,1.75) {};
    \node[LSwhite] (c) at (3,1.75) {};
    \node[LSwhite] (d) at (0,0.25) {};
    \node[LSwhite] (e) at (1.5,0.25) {};
    \node[LSwhite] (f) at (3,0.25) {};

    \draw (a)--(b)--(c);
    \draw (d)--(e)--(f);
    \draw (a)--(d);
    \draw (b)--(e);
    \draw (c)--(f);
  \end{scope}

\end{tikzpicture}
\end{center}

When a stone is placed, the corresponding vertex is removed, and its adjacent vertices are colored black.
\begin{center}
\begin{tikzpicture}[x=14pt,y=14pt]

  \draw[step=14pt] (0,0) grid (3,2);

  \node at (3.5,1) {$\to$};

  \begin{scope}[shift={(4,0)}]
    \draw[step=14pt] (0,0) grid (3,2);
    \fill (0.5,1.5) circle[radius=2.6pt];
    \draw (0,0)--(1,1);
    \draw (1,1)--(2,2);
  \end{scope}

  \begin{scope}[shift={(9,0)}]
    \node[LSwhite] (a) at (0,1.75) {};
    \node[LSwhite] (b) at (1.5,1.75) {};
    \node[LSwhite] (c) at (3,1.75) {};
    \node[LSwhite] (d) at (0,0.25) {};
    \node[LSwhite] (e) at (1.5,0.25) {};
    \node[LSwhite] (f) at (3,0.25) {};

    \draw (a)--(b)--(c);
    \draw (d)--(e)--(f);
    \draw (a)--(d);
    \draw (b)--(e);
    \draw (c)--(f);
  \end{scope}

  \node at (12.75,1) {$\to$};

  \begin{scope}[shift={(13.5,0)}]
    \node[LSblack] (g) at (1.5,1.75) {};
    \node[LSwhite] (h) at (3,1.75) {};
    \node[LSblack] (i) at (0,0.25) {};
    \node[LSwhite] (j) at (1.5,0.25) {};
    \node[LSwhite] (k) at (3,0.25) {};

    \draw (g)--(h);
    \draw (i)--(j)--(k);
    \draw (g)--(j);
    \draw (h)--(k);
  \end{scope}

\end{tikzpicture}
\end{center}

In LinkStones, a square adjacent to an occupied square remains available for all subsequent moves as long as it is empty. Thus edges between black vertices are unnecessary.

\begin{center}
\begin{tikzpicture}[x=14pt,y=14pt]

  \draw[step=14pt] (0,0) grid (3,2);
  \fill (0.5,1.5) circle[radius=2.6pt];
  \draw (0,0)--(1,1);
  \draw (1,1)--(2,2);

  \node at (3.5,1) {$\to$};

  \begin{scope}[shift={(4,0)}]
    \draw[step=14pt] (0,0) grid (3,2);
    \fill (0.5,1.5) circle[radius=2.6pt];
    \fill (1.5,1.5) circle[radius=2.6pt];
    \draw (0,0)--(1,1);
    \draw (1,0)--(2,1);
    \draw (2,1)--(3,2);
  \end{scope}

  \begin{scope}[shift={(9,0)}]
    \node[LSblack] (a) at (1.5,1.75) {};
    \node[LSwhite] (b) at (3,1.75) {};
    \node[LSblack] (c) at (0,0.25) {};
    \node[LSwhite] (d) at (1.5,0.25) {};
    \node[LSwhite] (e) at (3,0.25) {};

    \draw (a)--(b);
    \draw (c)--(d)--(e);
    \draw (a)--(d);
    \draw (b)--(e);
  \end{scope}

  \node at (12.75,1) {$\to$};

  \begin{scope}[shift={(13.5,0)}]
    \node[LSblack] (f) at (3,1.75) {};
    \node[LSblack] (g) at (0,0.25) {};
    \node[LSblack] (h) at (1.5,0.25) {};
    \node[LSwhite] (i) at (3,0.25) {};

    \draw (f)--(i)--(h);
  \end{scope}

\end{tikzpicture}
\end{center}

During play, the associated graph may become disconnected. The player to move can then place stones on black vertices in any component; that is, the position is the selective sum of the positions represented by the components. 
For example, the rightmost position above is the selective sum of an ${\cal N}$-position and a ${\cal P}$-position, and hence is an ${\cal N}$-position by Theorem 4.

We introduce a simple lemma.

\medskip

\begin{lemma}
Let $G=(V,E)$ be a finite star graph, that is, $V=\{v_1,v_2,v_3,\ldots,v_n\}$ and $E=\{\langle v_1,v_k\rangle\mid2\leq k\leq n\}$, where $n\geq2$. The LinkStones position on this graph in which $v_1$ (the center of the star) is white and all other vertices $v_2,v_3,\ldots,v_n$ are black is a $\mathcal P$-position.
\end{lemma}

\medskip

Indeed, whichever black vertices the first player occupies, the second player can occupy all remaining vertices, including $v_1$, on the next move. More generally, a LinkStones position is a ${\cal P}$-position if every edge joins a white vertex to a black vertex and every black vertex has at least one white neighbor.

\medskip

Using these properties, we have obtained weak solutions on several graphs. We present one such result. The $d$-dimensional hypercube graph has vertex set $V=\{(\varepsilon_1,\varepsilon_2,\ldots,\varepsilon_d)\mid\varepsilon_i\in\{0,1\}\}$ and edge set $E=\{\langle u,v\rangle\mid u,v\in V,\sum_{i=1}^d|u_i-v_i|=1\}$. All opening moves on the $d$-dimensional hypercube are equivalent, so the freedom of the opening move does not confer an advantage on the first player.

\medskip

\begin{theorem}
For LinkStones on a $d$-dimensional hypercube graph ($1\leq d\leq5$), the first player wins for $d=2,5$, and the second player wins for $d=1,3,4$.
\end{theorem}

\medskip

\textbf{Proof.} The cases $d=1,2$ are covered by Theorems 1 and 2: the second player wins for $d=1$ and the first player wins for $d=2$. We give explicit winning strategies for $d=3,4,5$.

For $d=3$, let the first player open at $(0,0,0)$. The second player occupies $(1,0,0)$, $(0,1,0)$, $(0,0,1)$, producing the star graph of Lemma 10 with center $(1,1,1)$. The second player can then occupy all remaining vertices on the next turn and wins.

For $d=4$, let the second player respond to $(0,0,0,0)$ by occupying only $(1,0,0,0)$. The six vertices available to the first player form two groups: $(0,1,0,0)$, $(0,0,1,0)$, $(0,0,0,1)$ and $(1,1,0,0)$, $(1,0,1,0)$, $(1,0,0,1)$. If exactly two vertices of either group are occupied, the remaining vertex becomes an isolated black vertex, and the first player cannot win. Thus it suffices to consider moves occupying respectively 3 and 3, 3 and 1, 3 and 0, 1 and 1, or 1 and 0 vertices from the two groups. We give explicit winning responses for the second player.
\begin{itemize}
\item If the first player occupies all of $(0,1,0,0)$, $(0,0,1,0)$, $(0,0,0,1)$ and $(1,1,0,0)$, $(1,0,1,0)$, $(1,0,0,1)$, the second player occupies $(0,1,1,0)$, $(0,1,0,1)$, $(0,0,1,1)$, leaving a star with center $(1,1,1,1)$ and winning.
\item If the first player occupies $(0,1,0,0)$, $(0,0,1,0)$, $(0,0,0,1)$ and $(1,1,0,0)$, the second player occupies $(1,1,0,1)$, $(1,1,1,0)$, leaving a graph with two white vertices $(0,1,1,1)$ and $(1,0,1,1)$ and all other vertices black (as shown below), and wins.

\begin{center}
\begin{tikzpicture}[x=18pt,y=18pt]

  \node[LSblack] (a) at (0,2) {};
  \node[LSblack] (b) at (2,2) {};
  \node[LSblack] (c) at (4,2) {};
  \node[LSblack] (d) at (0,0) {};
  \node[LSblack] (e) at (2,0) {};
  \node[LSblack] (f) at (4,0) {};

  \node[LSwhite] (g) at (1,1) {};
  \node[LSwhite] (h) at (3,1) {};

  \draw (g)--(a);
  \draw (g)--(b);
  \draw (g)--(d);
  \draw (g)--(e);
  \draw (h)--(b);
  \draw (h)--(c);
  \draw (h)--(e);
  \draw (h)--(f);

\end{tikzpicture}
\end{center}

\item If the first player occupies $(0,1,0,0)$, $(0,0,1,0)$, $(0,0,0,1)$, the second player occupies $(0,1,1,0)$, $(0,1,0,1)$, $(0,0,1,1)$, $(1,1,0,0)$, $(1,0,1,0)$, $(1,0,0,1)$, leaving a star with center \((1,1,1,1)\) and winning.
\item If the first player occupies $(0,1,0,0)$, $(1,1,0,0)$, the second player occupies $(0,0,1,0)$, $(0,0,0,1)$, $(1,1,1,0)$, $(1,1,0,1)$, leaving a graph with two white vertices \((0,1,1,1)\) and \((1,0,1,1)\) and all other vertices black. This is the same position as in the second case, and the second player wins.
\item If the first player occupies $(0,1,0,0)$, $(1,0,1,0)$, the second player occupies $(0,0,1,0)$, $(0,0,0,1)$, $(1,1,1,0)$, $(1,1,0,1)$, leaving two white vertices $(0,1,1,1)$ and $(1,0,1,1)$ and all other vertices black. This graph is isomorphic to the preceding graph with two white vertices, and the second player wins.
\item If the first player occupies $(0,1,0,0)$, the second player occupies $(0,1,1,0)$, $(0,1,0,1)$, $(1,1,0,0)$, $(1,0,1,0)$, $(1,0,0,1)$, leaving two white vertices $(0,0,1,1)$ and $(1,1,1,1)$ and all other vertices black. This graph is isomorphic to the preceding graph with two white vertices, and the second player wins.
\end{itemize}

This establishes a winning strategy for the second player.

For \(d=5\), by symmetry, we may assume that the second player responds to the opening move $(0,0,0,0,0)$ by occupying $(1,0,0,0,0)$, possibly together with other adjacent vertices. 
The first player occupies $(0,1,0,0,0)$, $(0,0,1,0,0)$, $(0,0,0,1,0)$, $(0,0,0,0,1)$ (excluding vertices already occupied by the second player), and $(1,1,0,0,0)$, $(1,0,1,0,0)$, $(1,0,0,1,0)$, $(1,0,0,0,1)$. In this position (\#), the white vertices are

  $(0,1,1,1,0)$, $(0,1,1,0,1)$, $(0,1,0,1,1)$, $(0,0,1,1,1)$, $(1,1,1,1,0)$, $(1,1,1,0,1)$,
  
  $(1,1,0,1,1)$, $(1,0,1,1,1)$, $(0,1,1,1,1)$, $(1,1,1,1,1)$,\\
and the black vertices are

  $(0,1,1,0,0)$, $(0,1,0,1,0)$, $(0,1,0,0,1)$, $(0,0,1,1,0)$, $(0,0,1,0,1)$, $(0,0,0,1,1)$, 

  $(1,1,1,0,0)$, $(1,1,0,1,0)$, $(1,1,0,0,1)$, $(1,0,1,1,0)$, $(1,0,1,0,1)$, $(1,0,0,1,1)$.
  
Note that the two vertices $(0,1,1,1,1)$ and $(1,1,1,1,1)$ are not adjacent to any black vertices and therefore cannot become black on the next move. For example, if the second player occupies only $(1,1,1,0,0)$, the first player can occupy

  $(0,1,1,0,0)$, $(0,1,0,1,0)$, $(0,1,0,0,1)$, $(0,0,1,1,0)$, 
  
  $(0,0,1,0,1)$, $(0,0,0,1,1)$, $(1,1,1,1,0)$, $(1,1,1,0,1)$\\
to obtain a bipartite graph (the vertex set is partitioned into white and black vertices, and every edge joins a white vertex to a black vertex) with white vertices $(0,1,1,1,1)$, $(1,1,0,1,1)$, $(1,0,1,1,1)$ and with the ten remaining vertices black, each adjacent to at least one white vertex. It follows that the first player wins. 
More generally, by symmetry, we may assume that the second player occupies at least one vertex whose first coordinate is 1. The first player then occupies all remaining black vertices whose first coordinate is 0 and whose last four coordinates contain exactly two 1s, together with all newly black vertices whose first coordinate is 1 and all black vertices in that layer having no white neighbors. The resulting position is bipartite, with $(0,1,1,1,1)$ white and $(1,1,1,1,1)$ black, and every black vertex has at least one white neighbor. Hence the first player wins. \hfill $\Box$

\medskip

\textbf{Remark.} 
As noted in the proof, regardless of the second player's move from position (\#), neither $(0,1,1,1,1)$ nor $(1,1,1,1,1)$ becomes black. On the following move, however, the first player can turn at least one of them black. Thus the first player can win by making a move that produces a bipartite graph in which one of these vertices is black and the other remains white. Looking back at the proof for $d=4$ from this perspective, after the first player opens at $(0,0,0,0)$ and the second player occupies only $(1,0,0,0)$, neither $(0,1,1,1)$ nor $(1,1,1,1)$ becomes black regardless of the first player's move. On the following move, the second player can turn at least one of them black. We see that the second player's strategy in the proof was to produce a bipartite graph in which one of the two vertices is black and the other remains white. Both the star graph in Lemma 10 and the graph illustrating a $\mathcal P$-position in the proof for $d=4$ are examples of such target bipartite graphs.

\smallskip

Thus the winner varies with $d$ for $d\leq5$, and no conjecture has yet been formulated for $d\geq6$.

\smallskip

\medskip

We next consider how the freedom of the opening move affects the outcome on general graphs. For trees (graphs containing no cycles, two examples of which are shown below), we obtain the following result.

\smallskip

\begin{theorem}
LinkStones on a connected tree is a second-player win if and only if the graph has a perfect matching.
\end{theorem}

\begin{center}
\begin{tikzpicture}[x=18pt,y=18pt]

  \begin{scope}
    \node[LSwhite,label=above:$v$]
      (a) at (0,2) {};
    \node[LSwhite] (b) at (0,0) {};
    \node[LSwhite] (c) at (1,1) {};
    \node[LSwhite] (d) at (2.5,1) {};
    \node[LSwhite] (e) at (3.5,2) {};
    \node[LSwhite] (f) at (3.5,0) {};
    \node[LSwhite] (g) at (3.5,3.2) {};
    \node[LSwhite] (h) at (4.8,2) {};

    \draw (a)--(c)--(b);
    \draw (c)--(d);
    \draw (e)--(d)--(f);
    \draw (g)--(e)--(h);
  \end{scope}

  \begin{scope}[shift={(6.3,0)}]
    \node[LSwhite] (i) at (0,2) {};
    \node[LSwhite] (j) at (1.3,2) {};
    \node[LSwhite] (k) at (0,0) {};
    \node[LSwhite] (l) at (1.3,0) {};
    \node[LSwhite] (m) at (2.3,1) {};
    \node[LSwhite] (n) at (3.8,1) {};
    \node[LSwhite] (o) at (4.8,2) {};
    \node[LSwhite] (p) at (4.8,0) {};
    \node[LSwhite] (q) at (6.1,2) {};
    \node[LSwhite] (r) at (6.1,0) {};

    \draw (i)--(j)--(m)--(l)--(k);
    \draw (m)--(n);
    \draw (q)--(o)--(n)--(p)--(r);
  \end{scope}

\end{tikzpicture}
\end{center}

On the tree shown on the left, the first player wins by opening at $v$. The tree on the right has a perfect matching consisting of five pairs of adjacent vertices. Wherever the first player places stones, the second player can win by occupying their matched partners. Since the occupied vertices always form a connected subtree, no two available vertices are adjacent. Hence the first player cannot occupy both endpoints of a matching edge in a single move. The second player can therefore always respond by occupying the matched partners of all vertices just occupied by the first player. After each move of the second player, every matched pair is either entirely occupied or entirely unoccupied. This gives a winning strategy for the second player. Thus the existence of a perfect matching implies a second-player win. Theorem 12 establishes that this condition is also necessary.

\medskip
\textbf{Proof of Theorem 12.} We show that the existence of a perfect matching is necessary for LinkStones on a tree to be a second-player win.

If $G$ is a tree, placing a stone at a vertex $v\in V$ separates the graph into as many subtrees as the degree of $v$, each with exactly one black vertex. We first consider and classify games on trees with exactly one black vertex. When the first player starts by occupying the designated black vertex, we call the tree an N-tree if the first player wins and a P-tree if the second player wins. By the properties of selective sums and trees, we obtain the following proposition.

\medskip

\begin{proposition}
On a tree, the first player wins by opening LinkStones at $v$ if and only if

\begin{quote}
all subtrees obtained by deleting $v$ are P-trees. ($\ast$)
\end{quote}

\relax
\end{proposition}

{\bf Proof.} 
After the opening move at $v$, the remaining position is the selective sum of the subtrees
obtained by deleting $v$, each with exactly one black vertex. 
By Theorem 4, this position is a ${\cal P}$-position if and only if all these subtrees are P-trees.
\hfill $\Box$

\medskip

We now consider the condition that the first player cannot win regardless of the opening vertex in a tree $G$, namely,

\begin{quote}
for every opening vertex $v$, at least one of the resulting subtrees is an N-tree. ($\ast\ast$)
\end{quote}
If the first player opens at a vertex $v$ of degree $D$, the tree separates into $D$ subtrees with the neighbors $u_1,u_2,\ldots,u_D$ of $v$ as their black vertices.

\begin{center}
\begin{tikzpicture}[x=18pt,y=18pt]

  \begin{scope}
    \node[LSwhite] (a) at (0,2) {};
    \node[LSwhite] (b) at (0,0) {};
    \node[LSwhite,label=below:$u_3$]
      (c) at (1,1) {};
    \node[LSwhite,label=below:$v$]
      (d) at (2.6,1) {};
    \node[LSwhite,label=below:$u_1$]
      (e) at (3.6,2) {};
    \node[LSwhite,label=below:$u_2$]
      (f) at (3.6,0) {};
    \node[LSwhite] (g) at (3.6,3.5) {};
    \node[LSwhite] (h) at (2.3,3.5) {};
    \node[LSwhite] (i) at (4.9,3.5) {};
    \node[LSwhite] (j) at (4.9,2) {};
    \node[LSwhite] (k) at (5.9,3) {};
    \node[LSwhite] (l) at (5.9,1) {};

    \draw (a)--(c)--(b);
    \draw (c)--(d);
    \draw (e)--(d)--(f);
    \draw (e)--(g);
    \draw (h)--(g)--(i);
    \draw (e)--(j);
    \draw (k)--(j)--(l);
  \end{scope}

  \node at (7,1.75) {$\longrightarrow$};

  \begin{scope}[shift={(8.1,0)}]
    \node[LSwhite] (a2) at (0,2) {};
    \node[LSwhite] (b2) at (0,0) {};
    \node[LSblack,label=below:$u_3$]
      (c2) at (1,1) {};
    \node[LSblack,label=below:$u_1$]
      (e2) at (2.8,2) {};
    \node[LSblack,label=below:$u_2$]
      (f2) at (2.8,0) {};
    \node[LSwhite] (g2) at (2.8,3.5) {};
    \node[LSwhite] (h2) at (1.5,3.5) {};
    \node[LSwhite] (i2) at (4.1,3.5) {};
    \node[LSwhite] (j2) at (4.1,2) {};
    \node[LSwhite] (k2) at (5.1,3) {};
    \node[LSwhite] (l2) at (5.1,1) {};

    \draw (a2)--(c2)--(b2);
    \draw (e2)--(g2);
    \draw (h2)--(g2)--(i2);
    \draw (e2)--(j2);
    \draw (k2)--(j2)--(l2);
  \end{scope}

\end{tikzpicture}
\end{center}

Suppose $D\geq2$ and the subtrees with black vertices $u_1$ and $u_2$ are both N-trees. Then the first player can win by opening at $u_1$ rather than at $v$. Indeed, since the subtree with black vertex $u_1$ is an N-tree, all subtrees obtained by occupying $u_1$ (except the one in the direction of $v$) are P-trees. Moreover, because the subtree with black vertex $u_2$ is an N-tree, the subtree with black vertex $v$ and neighbors $u_2,\ldots,u_D$ is a P-tree. Therefore, condition ($\ast\ast$) can be strengthened to the following:

\begin{quote}
for every opening vertex $v$, exactly one of the resulting subtrees is an N-tree.
\end{quote}
Thus, for each $v$, there is a unique subtree that is an N-tree. Let $u$ denote the black vertex of this N-tree when the opening move is at $v$, and write $v\to u$ (with $u$ uniquely determined by $v$). Since the N-tree is unique, all other subtrees obtained by deleting $v$ are P-trees. Hence, if the opening move is instead at \(u\), the subtree with black vertex $v$ is an N-tree: occupying $v$ leaves only P-trees. It follows from the uniqueness of the N-tree that $u\to v$. In this way, the vertices of $V$ are paired to form a perfect matching, proving Theorem 12.
\hfill $\Box$

\medskip

Consequently, determining whether LinkStones on an $n$-vertex tree is a second-player win reduces to determining whether the graph has a perfect matching. The $1\times N$ board considered in Theorem 1(i) is a tree and has a perfect matching if and only if $N$ is even, in agreement with Theorem 12.

\medskip

\section{Concluding remarks}
In this paper, we introduced LinkStones and presented several results for rectangular and periodic boards, as well as for certain classes of graphs. Our analysis demonstrates the importance of selective sums and suggests that the freedom of choice on the opening move plays a significant role in determining the outcome of the game.

Many problems concerning LinkStones remain open. In particular, the outcome on the standard $8\times8$ board has not yet been determined, and the analysis of rectangular boards with four or more rows remains a challenging problem. For games on graphs, determining the winner on higher-dimensional hypercubes and extending the characterization obtained for trees to other classes of graphs are natural directions for further research. Strong solutions and the determination of Sprague--Grundy numbers also remain largely unexplored.

\medskip

\section*{Acknowledgments}
This work was supported by JSPS KAKENHI (Grant Number JP21K12191 and JP25K15403) and JST SPRING (Grant Number JPMJSP2115).

\end{document}